\documentclass[12pt]{article}
\usepackage[utf8]{inputenc}
\usepackage[english]{babel}
\usepackage{amsmath,amssymb,amsthm,latexsym,amscd}

\newtheorem{theorem}{Theorem}
\newtheorem{definition}{Definition}

\title{Pseudofiniteness of Uncountably Categorical Unbounded Unars\footnote{{\em Mathematics Subject Classification:}
		03C20,05C63.
		\newline\indent \ \ \ The research was supported by the Science Committee of the MSHE RK (Grant No. AP26194247). } }
\author{A.A. Nuraly, E.R. Baissalov, N. D. Markhabatov\footnote{markhabatov@gmail.com
}}
\date{}

\begin{document}
	\maketitle
	
	\begin{abstract}
			We investigate the pseudofiniteness of complete uncountably categorical theories of unbounded unars. Particular attention is paid to the structure of the homogeneous component, the arrangement of its $\theta$-points, and the distribution of infinite trajectories in the prime model. The main result gives a necessary and sufficient criterion for pseudofiniteness. Namely, we prove that a theory $T$ is pseudofinite if and only if the $\theta$-points of the homogeneous component form a $\mathbb{Z}$-chain and, in the prime model of $T$, the number of semichains is equal to the number of antichains. 
		
		\textbf{Key words:} approximation of theory, uncountably categorical unar, pseudofinite theory, omega stable unar, semichain, antichain.
		
		\end{abstract}
		
		\vskip 9pt
		\section*{Introduction}

		Pseudofinite structures constitute an important class of objects in modern model theory, providing a natural bridge between finite and infinite mathematics. An infinite structure is called pseudofinite if it satisfies every first-order sentence that holds in all finite structures of the same signature. Equivalently, a structure is pseudofinite if it is elementarily equivalent to an ultraproduct of finite structures. 
		
		Pseudofiniteness allows one to study infinite structures using finite approximations while preserving their first-order properties.
		
		\section{Historical review}
		
		The foundations of the subject go back to Ax's study of the elementary theory of finite fields \cite{ax}. This work demonstrated that uniform properties of finite algebraic structures can be investigated by means of first-order logic and ultraproduct constructions. It also showed that infinite models obtained from finite structures may retain sufficiently strong algebraic and model-theoretic regularity. Subsequently, the study of pseudofinite structures was extended from fields to groups, rings, graphs, equivalence structures, unary algebras, and other algebraic systems.
		
		A general framework for approximation problems is obtained by considering families of complete theories and their accumulation points.
		
		\begin{definition} \textnormal{\cite{at}} Let $\mathcal{T}$ be a family of theories and $T$ be a theory such that $T\notin \mathcal{T}$. The theory $T$ is said to be {\it $\mathcal{T}$-approximated,} or  {\it approximated by the family $\mathcal{T}$}, or a {\it pseudo-$\mathcal{T}$-theory,} if for any formula $\varphi \in T$ there exists $T'\in \mathcal{T}$ for which $\varphi \in T'$. \end{definition}
		
		If the theory $T$ is $\mathcal{T}$-approximated, then $\mathcal{T}$ is said to be an \textit{ approximating family} for $T$, and theories $T'\in \mathcal{T}$ are said to be \textit{approximations} for $T$.

		The model theory of unars has developed along several closely related directions, including categoricity, elementary equivalence, stability-theoretic classification, the finite cover property, approximation by finite structures, and pseudofiniteness. More recent investigations extend these questions from structures with a single unary operation to acts over monoids and groups.
		
		One of the earliest systematic studies of unary structures was carried out by Shishmarev in \cite{Shishmarev}. He described theories in the language of one unary function that are categorical in countable and uncountable cardinalities. This result demonstrated that categoricity of a unar is determined by strong restrictions on the structure and multiplicities of its functional components. In particular, the lengths of cycles, the structure of trees attached to cycles, the cardinalities of fibres, and the number of components of each relevant isomorphism type become the principal invariants controlling categoricity. Shishmarev's results form the classical basis for the investigation of uncountably categorical unars.
		
		Complete theories of unars were studied in detail by Ivanov in
		\cite{iaa3,iaa1}. A unar can be regarded as a directed functional graph, and its elementary theory depends on the first-order properties of its connected components. Ivanov developed a structural description of complete theories of unars and obtained criteria for elementary equivalence. These criteria are expressed in terms of finite configurations visible in functional components: equalities among iterates of the unary function, cycle lengths, finite branching patterns, depths of predecessor trees, and the numbers of components realizing prescribed local configurations. Thus, elementary equivalence of unars can be reduced to comparison of appropriately truncated combinatorial invariants.
		
		In \cite{iaa2}, Ivanov investigated totally transcendental theories of unars. Since total transcendence is equivalent to $\omega$-stability for theories in a countable language, this work identifies the structural restrictions under which the space of types of a unar remains countable over every countable parameter set. The analysis relates total transcendence to the organization of connected components, the possible branching of inverse images, and the number of types determined by infinite trajectories. 
		
		The classification-theoretic behaviour of a single unary function was further studied by Toffalori. In \cite{ct2}, the problem of determining when the complete theory of a structure with one total unary function is classifiable in the sense of Shelah was considered. The analysis concerns stability, superstability, decomposition into functional components, and the invariants required to classify models up to isomorphism. It shows that the model-theoretic complexity of a unary function is governed by the possible orbit types and by the ways in which predecessor trees can be attached to periodic or nonperiodic trajectories.
		
		The finite cover property for theories of unary functions was studied in \cite{ct1}. This property is important in stability theory because, for a stable theory, the absence of the finite cover property is closely connected with stronger structural regularity and good behaviour of saturated models. 
		
	\begin{theorem} \textit{\cite{R}} Any complete theory of unars is superstable.\end{theorem}
		
		\begin{theorem} Let $T$ be a complete theory of unars. Then TFCE
		
		i. $T$ is omega stable;
		
		ii. $|S_1(T)|\leq \aleph_0$ \textit{\cite{ct2}};
		
		iii. $T$ is small, i.e. $|S_n(T)|\leq \aleph_0$, for $n\geq 1$ \textit{\cite{iaa2}}. \end{theorem}

		A new direction in the model theory of unars concerns their approximation by finite unary structures. In \cite{MND2}, a characterization of pseudofinite theories of unars was obtained, together with several necessary and sufficient conditions for pseudofiniteness. Various forms of approximation were considered both for arbitrary unars and for special classes, including strongly minimal, connected, bounded, and $\omega$-categorical unars. The paper also studies approximating sequences of finite unary structures and the relation between pseudofiniteness and smooth approximation. 
		
		The pseudofiniteness of connected unars was investigated by Efremov, Stepanova, and Chekanov in \cite{sec2}. Their analysis concentrates on connected acyclic unars and takes into account the number and arrangement of infinite chains. For connected acyclic unars containing no chains, separate necessary and sufficient conditions for pseudofiniteness were formulated, together with examples showing that these conditions do not coincide in full generality. It was proved that a coproduct of chains is pseudofinite; in particular, every individual chain is pseudofinite. At the same time, examples were constructed of nonpseudofinite connected acyclic unars containing exactly one chain. For the case of two chains, a necessary condition for pseudofiniteness and a corresponding nonpseudofinite example were obtained. 
		
		The construction of pseudofinite unars with prescribed infinite components was continued in \cite{NMB}. In that paper, a pseudofinite theory of a unar with an arbitrary number of semichains and antichains was constructed. Besides pseudofiniteness, its stability-theoretic properties were investigated. The resulting theory was shown to be $\omega$-stable, strengthening the general stability information available for complete theories of unars. Moreover, prime models of this theory were shown to be $\omega$-categorical and, consequently, smoothly approximable. 
		
		The pseudofiniteness of $S$-acts was initiated in \cite{sec1}. It was proved that if a pseudofinite $S$-act has only finitely many isomorphism types of finite cyclic subacts, then all its cyclic subacts are finite. It was also shown that a coproduct of finite $S$-acts is pseudofinite. As a consequence, every act over a finite group is pseudofinite. 
		
		A relative version of pseudofiniteness is provided by the notion of $T$-pseudofiniteness. If $T$ is a fixed theory, a model of $T$ is called $T$-pseudofinite when its first-order theory is approximated by finite models that also satisfy $T$. 
		
		General properties of $T$-pseudofinite models of universal theories were investigated in \cite{sec4}. For a universal theory $T$ having only finitely many isomorphism types of finite models, it was proved that every cyclic submodel of a $T$-pseudofinite model is finite. 
		The model theory of $T$-pseudofinite acts over abelian groups was developed in \cite{sec3}; a preliminary version of this approach was presented in \cite{sec5}. 
		
		An important consequence of \cite{sec3} is that ordinary pseudofiniteness and $T$-pseudofiniteness need not coincide. An act may be pseudofinite as a structure of its functional language but fail to be approximated by finite models of the prescribed theory of group actions. This phenomenon was illustrated using a quasicyclic group. 
		
		\section{Definitions and conventions}
		
		As usual, we will use the standard terminology. 
		
		\begin{definition}  A unar is a structure $\mathcal{U} = \langle U; f\rangle$
			where $f: U\to U$ is a unary operation on a set $U$. For any $u \in U$, let $f^0 (u) = u$, $f^{n+1} (u) = f (f^n (u))$ for all $n \in \omega$, $f^{-1} (u) = \{w \in U | f (w) = u\}$. A unar $\mathcal{U}$ is called a \textit{cycle} of length $n \in \omega$ if there exists $u \in U$ such that $U = \{f^i (u) | 0 \leq i < n\}$, $f^n (u) = u$, $f^i (u) \neq f^j (u)$ for all distinct $i, j \in \{0, \ldots, n-1\}$. A set $\{u_i | i \in \omega\} \subseteq U$ is called a \textit{semichain} if $f (u_i ) = u_{i+1} $ and $u_i \neq u_j$ for all distinct $i, j \in \omega$. A set $\{u_i | i \in \omega\} \subseteq U$ is called an infinite \textit{antichain} if $f(u_{i+1}) = u_i$ and $u_i \neq u_j$ for all distinct $i, j \in\omega$. If the cardinality of the set $\{w \in U | f (w) = u\}$ is $k$, we say that $u$ is a \textit{$k$-branching point}, or \textit{$k$-valence point}. In the language of the graph theory we say that $u$ is a point of \textit{degree} $k$.\end{definition}
		
		The \textit{root of depth} $n$ of an element $u$ is the set
		$K_n (u) = \{w \in\mathcal{U} |$ there is $ i \leq n$ such that $f^i (w) = u\}$.
		The \textit{root} of $u$ is
		$$K(u) =\bigcup_{i\in \omega}K_n (u).$$ A connected subset of the root $K_n (u)$ that contains $u$ is called a subroot of depth $n$ of the element $u$.
		
		\begin{definition} A theory $T$ is said to be \textit{bounded} if there exists a natural number $N$ such that the following formula is true in $T$:
			$$(\forall u)[\bigvee_{n,m=1}^{N}(f^n(u)=f^{n+m}(u))].$$ \end{definition}
		
		\begin{definition}
			(1) A discretely ordered set $\{a_i\}_{i\in I}$ of distinct elements of a unar is called a chain if $f(a_i)=a_{s(i)}$ for any non-maximal index $i\in I$, where $s(i)$ is the next element after $i$ with respect to the (discrete) order on $\mathcal{I}$. When the index structure $\mathcal{I}= (I, <)$ is the known structure with the standard (discrete) order, we call the aforementioned chain an $\mathcal{I}$-chain.
			
			(2) A unar is called \textit{unbounded} if it contains $n$-chains for any finite non-zero ordinal $n\in\omega$.
		\end{definition}
		
		The main goal of this note is to describe the theories of uncountably categorical unbounded unars and to give a criterion for the pseudofiniteness of the theory of such a unar.
		
		(1) For example, we introduce the concept of a connected component of a unar: it turns out that two elements $x$ and $y$ of a unar are connected if and only if they satisfy the formula
		\[ C_{m,n}(x,y) \leftrightharpoons f^m(x) = f^n(y) \]
		for some $m, n \in \omega$.
		
		(2) Another essential application relies on R.~Fra\''iss\'e's characterization of the elementary equivalence of two models of a finite relational language, which he gave in his dissertation. Namely, given partitions of two graphs $\mathcal{G} = \bigsqcup_{i\in I} G_i$ and $\mathcal{G}' = \bigsqcup_{i\in I} G'_i$ such that each piece of the partition is connected in its graph and $G_i \equiv G'_i$ for each $i\in I$, then $\mathcal{G}\equiv \mathcal{G}'$. It is clear that this also holds when unars are considered instead of graphs. We often use this fact in the following form: let $C$ be a connected component of a unar and $C'$ its elementary extension or restriction, i.e., $C \preceq C'$ or $C' \preceq C$. Then, if we replace $C$ with $C'$ in the unar, we obtain a unar elementarily equivalent to the given one.
		
		So, suppose we are given an unbounded, uncountably categorical unar having a complete theory $T$ in the language $L$. By the compactness theorem, it has an elementary extension with an $\omega$-chain. Again by the compactness theorem, there is an elementary extension of cardinality $\omega_1$ in which the type 
		\[ \{\neg C_{m,n}(x_i,x_j) : m, n \in \omega, i, j \in \omega_1, (m \neq n \lor i \neq j)\} \]
		is realized. This means that in the unique model of cardinality $\omega_1$ of the theory of this unar, there are $\omega_1$ connected components, each of which contains an $\omega$-chain. As a consequence, we obtain that in this model all connected components are countable (otherwise, by replacing all uncountable components with countable elementary substructures, we would obtain a different model---a contradiction with uncountable categoricity).
		
		\begin{definition}
			The valency of an element $a$ of a unar is the cardinality of the set $f^{-1}(a)$.
		\end{definition}
		
		Another property of our unar: the valencies of the elements of our unar are uniformly bounded by some natural number (otherwise, by compactness, there would be an element of infinite valency, and in a model of cardinality $\omega_1$ the component of such an element would have cardinality $\omega_1$, since the model of cardinality $\omega_1$ is saturated). Therefore, each component is the algebraic closure of any of its elements.
		
		Due to uncountable categoricity, in the model of cardinality $\omega_1$, a connected component of a certain isomorphism type occurs $\omega_1$ times (while components of other types occur only a finite number of times); we will call components of this type homogeneous.
		
		An elementary extension of any infinite component (in fact, of any set of components whose union is infinite) consists of the simple addition of some set of homogeneous components. In particular, this is true for the homogeneous component itself. Consequently, a homogeneous component contains a $\mathbb{Z}$-chain (we know that it contains an $\omega$-chain, which means, by compactness, it has an elementary extension with a $\mathbb{Z}$-chain).
		
		Consider one such homogeneous component as a separate unar with a complete theory $T_h$. It is clear that the models of $T_h$ will be unars consisting of any number of homogeneous components. A single homogeneous component will be the minimal prime model of the theory $T_h$.
		
		\textbf{Remark.} Consider the set of 1-types of our theory $T$. If a 1-type is realized in two connected components, then these components are isomorphic (due to the homogeneity of the model of cardinality $\omega_1$); obviously, the converse is also true. That is, one can speak of the isomorphism type of a component as the set of 1-types realized in it: for isomorphic components, these sets coincide, and for non-isomorphic ones, the sets do not intersect.
		
		\section*{Models and Formulas of the Theory $T_h$}
		
		First, let us study the theory $T_h$; all concepts used in this section refer to $T_h$. We remind once again that the models of this theory are all possible (disjoint) unions of some set of homogeneous components, and only them.
		
		The set of 1-types of our theory $T_h$ is finite, since they are all realized in the prime model. Each of these types is isolated by a formula; let us denote the set of these formulas by $\{\theta_1(x), \dots, \theta_n(x)\}$.
		
		For each $1 \le i \le n$, there is a set $P_i \subseteq \{1, 2, \dots, n\}$ and $q_i \in \{1, 2, \dots, n\}$ such that:
		
		\begin{equation}\label{eq:1}
			T_h \vdash \theta_i(f(x)) \rightarrow \bigvee_{j\in P_i} \theta_j(x)
		\end{equation}
		
		\begin{equation}\label{eq:2}
			T_h \vdash \theta_i(x) \rightarrow \theta_{q_i}(f(x)).
		\end{equation}
		
		An element satisfying the formula $\theta_i(x)$ will be called a \textit{$\theta_i$-point}, $1 \le i \le n$.
		
		A homogeneous component contains an $\mathbb{Z}$-chain, and in this chain there occur several $\theta_i$-points for some $1 \le i \le n$. Consequently, according to property (2) of our model for the theory $T_h$, a period in the direction of the function $f$ arises in this $\mathbb{Z}$-chain, starting with this repeating $\theta_i$-point. Let us choose the shortest of the periods; let $m$ be the length of the shortest period. Without loss of generality, we can assume that $q_i = i+1$ for $1 \le i \le m-1$ and $q_m = 1$, i.e., the period consists of the initial $\theta_i$-points, $1 \le i \le m$.
		
		Thus, $i \in P_{i+1}$ for $1 \le i \le m-1$ and $1 \in P_m$. Using property (1) of our model for $T_h$, one can move against the direction of the function, and from a connected component one can select a periodic $\mathbb{Z}$-chain with the shortest period length $m$, consisting of $\theta_i$-points, $1 \le i \le m$.
		
		Let us denote by $\theta(x)$ the formula $\bigvee_{1\le i\le m} \theta_i(x)$ and the set of $\theta$-points as the union of the sets of $\theta_i$-points, $1 \le i \le m$. Elements that are not $\theta$-points are distinguished by a formula saying that ``the point has prehistories of length no more than $n-m$'' (the prehistory of a point $a$ is any chain whose last element is the point $a$). Therefore, $\theta$-points are distinguished by a formula saying that ``the point has prehistories of length $n-m+1$''.
		
		So, in each homogeneous connected component there is an $\mathbb{Z}$-chain consisting of $\theta$-points. Further, two cases are possible (A and B):
		
		\textbf{Case A.} There is a $\theta$-point that does not belong to an $\mathbb{Z}$-chain consisting of $\theta$-points. Since the set of $\theta$-points is closed under the function $f$, we can consider the submodel of the component consisting of $\theta$-points: it has the form of an infinite tree without a root. And note a very important property of this tree: it contains infinitely many points of valency $\ge 2$.
		
		\textbf{Case B.} All $\theta$-points of the component form a $\mathbb{Z}$-chain. Elements of the component that are not $\theta$-points are attached to this $\mathbb{Z}$-chain as parts of a finite tree of height at most $n-m$.
		
		\section*{Return to the Model of Cardinality $\omega_1$ of the Theory $T$}
		
		Let us return to the model $\mathcal{M}$ (unar) of cardinality $\omega_1$ of our original theory $T$.
		
		Suppose Case A holds. Let the $\theta$-formula $\theta(x)$ say that ``$x$ has prehistories of length $n-m+1$''.
		
		Note that the formula $\theta(x) \rightarrow \theta(f(x))$ holds on all homogeneous components of the model $\mathcal{M}$, meaning the negation of this formula holds only on a countable subset of $\mathcal{M}$. But $\mathcal{M}$ is saturated, so the negation of the formula $\theta(x) \rightarrow \theta(f(x))$ holds only on a finite subset of $\mathcal{M}$. Let us denote this finite set by $A$. Note that $A \subset \theta(\mathcal{M})$.
		
		The formula $\theta(x) \land \exists y (\theta(y) \land f(y)=x)$ also fails only on a finite subset of $\theta(\mathcal{M})$, which we denote by $B$, since it holds on the $\omega$-part of all homogeneous components.
		
		Let us pass to the relational language $L_R = \{=, F\}$, where the binary relation $F(x,y)$ replaces the formula $f(x)=y$, and consider the submodel with the universe $\theta(\mathcal{M})$, i.e., the submodel $\mathcal{M}' = \langle \theta(\mathcal{M}); =, F \rangle$. In this submodel, $F$ is a partial function with domain $\theta(\mathcal{M}) \setminus A$ and range $\theta(\mathcal{M}) \setminus B$.
		
		\textbf{Remark.} Let us note some sentences and formulas that hold in the model $\mathcal{M}'$.
		\begin{enumerate}
			\item The set $A$ is defined by the formula $\neg \exists y F(x,y)$.
			\item The set $B$ is defined by the formula $\neg \exists y F(y,x)$.
			\item The sentence $\Phi \equiv \forall x (\exists y F(x,y) \rightarrow \exists^1 y F(x,y))$ asserts that $F$ is a partial function.
			\item The sentence $\Psi_k \equiv \exists^{\ge k} x (\exists^{\ge 2} y F(y,x))$, where $0 < k \in \omega$, says that there are at least $k$ elements of valency $\ge 2$.
		\end{enumerate}
		
		Let $l$ be the number of elements of the set $B$ and let $\Theta \equiv \exists^{\le l} x (\neg \exists y F(y,x))$. Then the sentence $\Phi \land \Theta \land \Psi_{l+1}$, true in the model $\mathcal{M}'$, has no finite model. By contradiction, assume that there is a model of the sentence $\Phi \land \Theta \land \Psi_{l+1}$ having $N$ elements. Then the sentences $\Phi$ and $\Psi_{l+1}$ imply that in this finite model the range of the partial function $F$ contains at most $N - l - 1$ elements, while the sentence $\Theta$ says that it contains more than $N - l$ elements; we have reached a contradiction.
		
		The sentence $\Phi \land \Theta \land \Psi_{l+1}$, true in the model $\mathcal{M}'$, is expressible in the model $\mathcal{M}$ as well by relativization (see [\cite{CK} ex. 5.2.20]). To do this, in $\Phi \land \Theta \land \Psi_{l+1}$, the quantifier $\forall u (\dots)$ must be replaced by the quantifier $\forall u (\theta(u) \rightarrow \dots)$, and the quantifier $\exists u (\dots)$ by the quantifier $\exists u (\theta(u) \land \dots)$. It is clear that the resulting sentence, true in $\mathcal{M}$, has no finite model.
		
		Thus, we have shown that in Case A, the model $\mathcal{M}$ is not pseudofinite.
		
		Now let us consider Case B. For this, we need to conduct a deeper investigation of the formulas and sentences of the theory $T_h$.
		
		Recall the situation we have in this case. In the theory $T_h$, there are $n$ 1-types, isolated by the formulas $\{\theta_1(x), \dots, \theta_n(x)\}$. Each homogeneous component contains a $\mathbb{Z}$-chain consisting of $\theta_i$-points, $1 \le i \le m$. The chain is periodic: 
		\[ T_h \vdash \theta_i(x) \rightarrow \theta_{i+1}(f(x)) \text{ for } 1 \le i \le m-1 \text{ and } T_h \vdash \theta_m(x) \rightarrow \theta_1(f(x)). \]
		
		For convenience, we will use the previously introduced concept of a $\theta$-point, where $\theta(x) \leftrightarrow \bigvee_{1 \le i \le m} \theta_i(x)$.
		
		The remaining elements of the component that do not belong to this $\mathbb{Z}$-chain realize 1-types isolated by the formulas $\{\theta_{m+1}(x), \dots, \theta_n(x)\}$. For each $1 \le i \le m$, a finite tree $T^i$ is attached to the $\theta_i$-point, consisting of some $\theta_j$-points, where $m+1 \le j \le n$ (the root of this tree is the $\theta_i$-point; the tree can consist of a single root if the valency of the root is 1). The height of the trees $T^i$, $1 \le i \le m$, is bounded by some number $h \le n-m$. Furthermore, we know that the valency of elements is also globally bounded by some number. As a consequence, all trees $T^i$, $1 \le i \le m$, are finite. Thus, if an element $x$ is the end of an $(h+2)$-chain, then the number of elements attached to the chain $(x, f(x), \dots, f^{m-1}(x))$ is equal to the same number $K := \sum_{i=1}^m |T^i|$.
		
		\textbf{Remark.} The fact that $x$ is the end of an $(h+2)$-chain means that $x$ and its preceding elements are $\theta$-points. Consequently, all elements of the chain $(x, f(x), \dots, f^{m-1}(x))$ are also $\theta$-points. The independence of the number $K$ from the $\theta$-point $x$ is a consequence of the periodicity of the chain of $\theta$-points.
		
		We want to write one important axiom of the theory $T_h$ in the metalanguage. It is easy to understand that it can be expressed as an elementary sentence of the language $L$. This \textit{axiom} \textbf{Ax1} has the form $\forall x \beta(x)$, where the formula $\beta(x)$ says: ``if there exists an $(h+2)$-chain $z_0, \dots, z_h, x$, then no more than $K$ elements are attached to the chain $(x, f(x), \dots, f^{m-1}(x))$''.
		
		How to write the relation ``$y$ is attached to the chain $(x, f(x), \dots, f^{m-1}(x))$'' with a formula? It is written by a formula that says: ``there exists a chain of length $\le n$ starting at $y$ and ending at $f^{m-1}(x)$, not containing the element $z_h$''.
		
		The diagram of a $\theta$-point $x$ is an open formula containing the variables $z_0, \dots, z_h$, $ y_1, \dots, y_{K-m}, x$ and using them to describe the elements attached to the chain $(x, f(x), \dots$, $f^{m-1}(x))$. In particular, it says that $z_0, \dots, z_h, x$ is a chain, and using the variables $y$ it describes the trees $T^i$, $1 \le i \le m$, attached to the chain $(x, f(x), \dots, f^{m-1}(x))$. It is clear that due to the axiom Ax1, in this description it is not necessary to specify which elements corresponding to the variables $y$ have valency 0.
		
		As the formula $\theta_i(x)$ isolating the type, we take the $\exists$-closure (with respect to the variables $y, z$) of the diagram of a $\theta_i$-point, $1 \le i \le m$.
		
		Why is this so important? The fact is that if we consider the saturated model of the theory $T_h$ as a submodel of $\mathcal{M}$ obtained by removing non-homogeneous components, then the satisfiability of the formulas $\theta_i(x)$, $1 \le i \le m$, does not depend on which model we consider it in, since the diagram describes the position of the element within its connected component.
		
		\textbf{Remark.} The theory $T_h$ is pseudofinite. For this, it is sufficient to note that its model is elementarily equivalent to an ultraproduct of finite models, in each of which the $\theta$-points form a finite $\theta$-cycle.
		
		Now we return to the saturated model $\mathcal{M}$ of cardinality $\omega_1$ of the theory $T$. Let us denote by $\mathcal{M}_h$ the submodel consisting of all homogeneous components of the model $\mathcal{M}$. We know that $\mathcal{M}_h \models T_h$, and we will call the universe of the model $\mathcal{M}_h$ the homogeneous part of the model $\mathcal{M}$. Let us write down a finite list of formulas (with one free variable $x$), each of which holds on the entire homogeneous part of $\mathcal{M}$. As before, the formula $\theta(x)$ says that ``$x$ is the last element of an $(h+2)$-chain''.
		
		\begin{align*}
			\Phi_1(x) &\equiv \theta(x) \rightarrow \theta(f(x)) \\
			\Phi_2(x) &\equiv \theta(x) \rightarrow \exists^1 y (\theta(y) \land f(y)=x) \\
			\Phi_3(x) &\equiv \beta(x) \text{ (see Ax1)} \\
			\Phi_4(x) &\equiv \theta(x) \leftrightarrow \bigvee_{1\le i\le m} \theta_i(x) \\
			\Phi_5(x) &\equiv \theta_i(x) \rightarrow \theta_{i+1}(f(x)) \text{ for } 1 \le i \le m-1 \\
			\Phi_6(x) &\equiv \theta_m(x) \rightarrow \theta_1(f(x)) \\
			\Phi_7(x) &\equiv \theta_i(x) \rightarrow \neg \theta_j(f(x)) \text{ for } (1 \le i < m \text{ and } i+1 \neq j) \text{ or } (i = m \text{ and } 1 < j \le m).
		\end{align*}
		
		Each of these formulas fails only on some finite subset. We denote the union of these finite sets by $A^*$. These formulas hold on the complement of the set $A^*$.
		
		If the non-homogeneous part of the model $\mathcal{M}$ is finite, then $T$ is pseudofinite (this can again be proved using ultraproducts). If the non-homogeneous part is infinite, we denote it by $\mathcal{M}_p$, then it will be the prime model of the theory $T$ and $\mathcal{M}_p \preceq \mathcal{M}$. Note that in this case $A^* \subset \mathcal{M}_p$ and $\mathcal{M}_p$ does not contain a homogeneous component.
		
		Consider an element $a \in \theta(\mathcal{M}_p) \setminus A^*$ and investigate its $f$-prehistory. Since the element $a$ satisfies the formula $\Phi_2(x)$, there is a unique element $b \in \theta(\mathcal{M}_p)$ such that $f(b)=a$; we can denote $b = f^{-1}(a)$. If $f^{-1}(a) \in \theta(\mathcal{M}_p) \setminus A^*$, we continue further and consider $f^{-2}(a)$, and so on. The following cases are possible:
		
		(1) The sequence $\{f^{-i}(a) : i \in \omega\}$ does not contain repetitions and all its terms lie in $\theta(\mathcal{M}_p) \setminus A^*$. Since $\mathcal{M}_p$ does not contain homogeneous components, we have $\{f^i(a) : i \in \omega\} \not\subseteq \theta(\mathcal{M}_p) \setminus A^*$. Let $t \in \omega$ be the smallest such that $f^t(a) \in A^*$. Such a $t$ can be found, since all elements from $\theta(\mathcal{M}_p) \setminus A^*$ satisfy the formula $\Phi_1(x)$. Then the set $\{f^{-i}(c) : i \in \omega\}$, where $c = f^{t-1}(a)$, will be called an $\omega^*$-chain ascending to the set $A^*$ (or simply an $\omega^*$-chain). Note that $f^t(a) \in \theta(\mathcal{M}_p)$.
		
		(2) $\{f^{-i}(a) : i \in \omega\} \not\subseteq \theta(\mathcal{M}_p) \setminus A^*$. Let $r \in \omega$ be the smallest such that $f^{-r}(a) = d \in A^*$. If $\{f^{i+1}(d) : i \in \omega\} \subseteq \theta(\mathcal{M}_p) \setminus A^*$ and the sequence $\{f^{i+1}(d) : i \in \omega\}$ does not contain repetitions, then we call this set an $\omega$-chain descending from the set $A^*$ (or simply an $\omega$-chain). Again, note that $f^{-r}(a) \in \theta(\mathcal{M}_p)$.
		
		(3) The sequence $\{f^{i+1}(d) : i \in \omega\} \subseteq \theta(\mathcal{M}_p) \setminus A^*$ from the previous item is periodic. In this case we call it a $\theta$-cycle; its period is divisible by $m$ and it is contained in a finite component.
		
		(4) None of the conditions (1), (2), and (3) are satisfied; then $a$ is contained in a finite chain, the beginning and end of which lie in $A^*$. Such a chain, in which all elements except the beginning and the end belong to $\theta(\mathcal{M}_p) \setminus A^*$, will be called a bridge over $A^*$. Note that the beginning and the end of each bridge over $A^*$ lie in $\theta(\mathcal{M}_p)$, therefore the total number of bridges is finite.
		
		\begin{theorem}
			The theory $T$ is pseudofinite if and only if the $\theta$-points of the homogeneous component form a $\mathbb{Z}$-chain and, in the prime model, the number of semichains and antichains are equal.
		\end{theorem}
		
		\begin{proof}
			It is sufficient to consider the case when the $\theta$-points of the homogeneous component form a $\mathbb{Z}$-chain. Consider the subset $C$ of the model $\mathcal{M}_p$ obtained by the union of all $\theta$-cycles. If $C$ is infinite, then, as already noted, in $C$ there occur finite $\theta$-cycles of arbitrarily large length, and moreover, only a finite number for each fixed finite length. It is well known that the theory $Th(\langle C; =, f \rangle)$ is pseudofinite, and it is obvious that the same is true if $C$ is finite. Therefore, the pseudofiniteness of our theory $T$ is equivalent to the pseudofiniteness of the theory $Th(\langle \mathcal{M}_p \setminus C; =, f \rangle)$, hence, we can assume that $\mathcal{M}_p$ does not contain $\theta$-cycles. In this case, each component of the model $\mathcal{M}_p$, being non-homogeneous, contains some element from $A^*$. This means that $\mathcal{M}_p$ contains a finite number of connected components, each of which intersects with $A^*$. Again, reasoning as above, we can assume that each component of the model $\mathcal{M}_p$ is infinite and contains at least one semichain or antichain. We proceed to the proof of the theorem.
			
			\textbf{Necessity.} Suppose that $T$ is pseudofinite. As in Case A, we pass to the consideration of the model $\mathcal{M}' = \langle \theta(\mathcal{M}_p); =, F \rangle$, which is also pseudofinite. Again, as in Case A, let us denote by $A$ the finite set of elements that do not satisfy the formula $\theta(x) \rightarrow \theta(f(x))$. It is clear that $A \subset \theta(\mathcal{M}_p)$ and in the model $\mathcal{M}'$, the set of elements $\theta(\mathcal{M}_p) \setminus A$ coincides with the domain of definition of the partial function $F$. We can turn $\mathcal{M}'$ into a unar $\mathcal{M}_\theta = \langle \theta(\mathcal{M}_p); =, f \rangle$ by redefining $f$ on $A$ identically: $f(a)=a$ for all $a \in A$, and $f$ coincides with $F$ on the remaining elements. Since $f$ is definable in $\mathcal{M}'$, the unar $\mathcal{M}_\theta$ is pseudofinite.
			
			Let us introduce the concept of the weight $w(a)$ of an element $a$: we set $w(a) = v(a) - 1$, where $v(a)$ denotes the valency of the element $a$. The weight of a unar is the sum of the weights of all its elements, if this sum exists. The weight of a finite unar is zero. The weight of the infinite unar $\mathcal{M}_\theta$ exists, since all elements from $\theta(\mathcal{M}_p) \setminus A^*$ have valency 1, and the set $\theta(\mathcal{M}_p) \cap A^*$ is finite. It is clear that since the unar $\mathcal{M}_\theta$ is pseudofinite, its weight is equal to zero.
			
			Suppose that in $\mathcal{M}_p$ there are $k$ pieces of semichains and $l$ pieces of antichains; they are all located in $\mathcal{M}_\theta$. Let us perform the following transformation on the unar $\mathcal{M}_\theta$: we remove all these chains, and if the function $f$ maps an element $a$ from $\theta(\mathcal{M}_p) \cap A^*$ into an $\omega$-chain, then we redefine $f$ as $f(a)=a$. We obtain a finite unar with weight $l - k = 0$, meaning $l = k$.
			
			\textbf{Remark.} Note that for the proof of necessity, we only needed the formulas $\Phi_1(x)$ and $\Phi_2(x)$.
			
			\textbf{Sufficiency.} If the number of semichains and antichains is the same, then we can partition the set of chains into pairs of semichains and antichains. Using the periodicity expressed by the formulas $\Phi_4(x)$, $\Phi_5(x)$, and $\Phi_6(x)$, each pair can be replaced by a bridge of sufficiently large length to obtain a finite model on which a pre-selected sentence, true in the model $\mathcal{M}_p$, is satisfied.
			
			As for the elements that are not $\theta$-points, there are no problems if they are contained within the trees $T^i$, $1 \le i \le m$, attached to the semichains or antichains, thanks to the formulas $\Phi_3(x)$ and $\Phi_7(x)$. And the number of points contained within trees attached to $A^*$ or not attached to a $\theta$-point is finite, so they do not hinder the construction of the aforementioned finite model.
		\end{proof}
		
		\section{Conclusion}
		We obtained a complete criterion for the pseudofiniteness of uncountably categorical theories of unbounded unars. Such a theory is pseudofinite precisely when the $(\theta)$-points of its homogeneous component form a $(\mathbb{Z})$-chain and the numbers of semichains and antichains in its prime model coincide. Thus, pseudofiniteness is determined entirely by the interaction between the homogeneous component and the distribution of infinite trajectories in the prime model.
		
		\section*{Acknowledgments}
		
		The authors thanks the participants of the seminar on the theory of models named after Academician A.D. Taimanov (Astana). 
		
		\section*{AI statement} Generative AI was not used to write this paper or generate any of the ideas
		presented here.

		\bigskip
		\begin{center}
			\emph{Author Information}%\footnote{The author's name is presented in the order: First, Middle and Last Names.}
		\end{center}
		
		\textbf{Adilkhan Alimkhanuly Nuraly} --- PhD Student of Department of Fundamental Mathematics, L.N. Gumilyov Eurasian National University,  2 Satbaev st., Astana, 10000,  Kazakhstan; e-mail: \emph{nuraly\_aa\_2@enu.kz};\\ https://orcid.org/0009-0003-5443-0575  \vspace{6pt}
		
		\textbf{Yerzhan Rakhmetollauly Baissalov} --- Can. Physics and Mathematics Sciences, Department of Cryptology, L.N. Gumilyov Eurasian National University, Qajymuqan 13, Astana, 010008, Kazakhstan; e-mail: \emph{baisalov\_yer@enu.kz} https://orcid.org/0009-0007-4511-
		5476 \vspace{6pt}
		
		\textbf{Nurlan Darkhanuly Markhabatov} (\emph{corresponding author}) --- Can. Physics and Mathematics Sciences, Department of Cryptology, L.N. Gumilyov Eurasian National University, Qajymuqan 13, Astana, 010000, Aqmola,
		Kazakhstan; e-mail: \emph{markhabatov@gmail.com}; https://orcid.org/0000-0002-5088-0208

	\end{document}